\documentclass[12pt,a4paper]{article}
\usepackage{latexsym,amssymb,amsfonts,amsmath,amsthm,nccmath,float,enumitem,setspace,bm,authblk,appendix}
\usepackage[usenames,dvipsnames]{xcolor}
\usepackage[hidelinks]{hyperref}
\usepackage[margin=1.83cm]{geometry}

\hypersetup{
    colorlinks,
    linkcolor={red!80!black},
    citecolor={blue!80!black},
    urlcolor={blue!80!black}
}

\newtheorem{Theorem}{Theorem}[section]
\newtheorem{Proposition}{Proposition}[section]

\newtheorem{Conjecture}{Conjecture}[section]

\newtheorem{Lemma}{Lemma}[section]

\numberwithin{equation}{section}

\allowdisplaybreaks

\let\oldproofname=\proofname
\renewcommand{\proofname}{\rm\bf{\oldproofname}}

\newcommand{\gaussm}[3]{\genfrac{[}{]}{0pt}{}{#1}{#2}_{#3}}

\begin{document}
	
\title{On the nonexistence of Steiner systems in finite classical polar spaces}
	
\author[a]{Lei Xu}
\author[a,b]{Tao Feng}
\author[a]{Shikang Yu}

\affil[a]{School of Mathematics and Statistics,
Beijing Jiaotong University, Beijing 100044, P. R. China}

\affil[b]{Hebei Provincial Key Laboratory of Mathematical
Theory and Analysis for Network and Data Science,
Beijing Jiaotong University, Beijing 100044, P. R. China}

\affil[ ]
{{xuxinlei@bjtu.edu.cn},
{tfeng@bjtu.edu.cn},
{healthyu@bjtu.edu.cn}}

\renewcommand*{\Affilfont}{\small\it}
\date{}
\maketitle
	
\begin{abstract}
  An $\mathcal{S}(t,k,r)_Q$, called a $Q$-Steiner system, is a set $\mathcal P$ of $k$-subspaces of a finite classical polar space $\mathcal Q$ of rank $r$ and type $Q$ such that every $t$-subspace of $\mathcal Q$ is contained in exactly one member of $\mathcal P$. Schmidt and Wei{\ss} showed that an $\mathcal{S}(r-1,r,r)_Q$ exists when $Q=\Omega^+(2r,q)$, and conjectured that this is the only possible case for $1<t<r$ and $k=r$. In this paper, we show that no $\mathcal{S}(r-1,r,r)_Q$ exists if $Q=\mathrm{U}(2r+1,q^2)$ with $r\geq 4$, or if $Q=\Omega^-(2r+2,q)$ with $r\geq 5$. We also show that no $\mathcal{S}(2,r,r)_Q$ exists if $Q=\mathrm{U}(2r+1,q^2)$ with $r\geq 4$. Combining these results with previously known nonexistence results, we obtain the following necessary condition: if an $\mathcal{S}(t,r,r)_Q$ with $1<t<r$ exists, then one of the following holds: $t=2$, $r=3$ and $Q=\mathrm{U}(7,q^2)$ with $q\geq 3$; $t=2$, $r$ is odd, $Q=\Omega^-(2r+2,q)$ with $(r,q)\notin\{(3,2),(3,3),(5,2)\}$; $t=3$, $r=4$ and $Q=\Omega^-(10,q)$ with $q\geq 4$; or $t=r-1$ and $Q=\Omega^+(2r,q)$. We also examine the case $k=r-1$. We prove that, for $r\geq 5$, no $\mathcal{S}(t,r-1,r)_Q$ exists when $1\leq t<r-1$. Since the collection of all $(r-1)$-subspaces of $\mathcal Q$ forms an $\mathcal{S}(r-1,r-1,r)_Q$, this completely determines the existence of $\mathcal{S}(t,r-1,r)_Q$ for $r\geq 5$.
\end{abstract}


\footnotetext{Supported by NSFC under Grant 12271023}


\section{Introduction}

Let $t,k,v, \lambda$ be positive integers with $t\leq k\leq v$, and let $q$ be a prime power. Let $V$ be a $v$-dimensional vector space over the finite field $\mathbb{F}_q$, and let $\mathcal B$ be a collection of $k$-dimensional subspaces ($k$-subspaces for short) of $V$, called \emph{blocks}. The pair $(V,\mathcal B)$ is called a \emph{$t$-$(v,k,\lambda)_q$ design}, or a \emph{subspace design}, if every $t$-subspace of $V$ is contained in exactly $\lambda$ blocks of $\mathcal B$. Subspace designs were introduced independently by Cameron \cite{Cameron74,Cameron74-1} and Delsarte \cite{Delsarte76}. In a $t$-$(v,k,\lambda)_q$ design, for every $0\leq i\leq t-1$, the number of blocks containing a given $i$-subspace of $V$ is $\lambda \gaussm{v-i}{t-i}{q}/\gaussm{k-i}{t-i}{q}$ (see \cite[Lemma~4.1(1)]{Suzuki}), where
$\gaussm{a}{b}{q}:=\prod_{j=1}^{b}\frac{q^{a-b+j}-1}{q^j-1},$
called the \emph{Gaussian binomial coefficient}, is the number of $b$-subspaces of an $a$-dimensional vector space over $\mathbb{F}_q$. Thus a $t$-$(v,k,\lambda)_q$ design exists only if $\lambda\gaussm{v-i}{t-i}{q}\equiv 0 \pmod{\gaussm{k-i}{t-i}{q}}$ for every $0\leq i\leq t-1$.

Fazeli, Lovett, and Vardy \cite{FLV} showed that, for any prime power $q$, any positive integer $t$ and any integer $k>12(t+1)$, if $v\geq ckt$ for a sufficiently large absolute constant $c$, then there exists a $t$-$(v,k,\lambda)_q$ design for some positive integer $\lambda$, with at most $q^{12(t+1)v}$ blocks and no repeated blocks. Keevash, Sah, and Sawhney \cite{KSS22} proved that for any positive integers $\lambda,k,t$ with $k>t$, and any prime power $q$, if $v$ is sufficiently large and satisfies $\lambda\gaussm{v-i}{t-i}{q}\equiv 0 \pmod{\gaussm{k-i}{t-i}{q}}$ for every $0\leq i\leq t-1$, then there exists a $t$-$(v,k,\lambda)_q$ design without repeated blocks. 

A $t$-$(v,k,1)_q$ design is called a \emph{$q$-Steiner system} and is denoted by $\mathcal{S}_q(t,k,v)$. Braun, Etzion, \"Osterg{\aa}rd, Vardy, and Wassermann \cite{BEOVW} constructed an $\mathcal{S}_2(2,3,13)$, providing the first example of a $q$-Steiner system with $1<t<k<v$.

The notion of designs can also be generalized to finite classical polar spaces. Let $V$ be a $v$-dimensional vector space over the finite field $\mathbb F_q$, and let $\mathcal Q$ denote the set of all totally isotropic subspaces of $V$ with respect to a given nondegenerate reflexive sesquilinear form, or the set of all totally singular subspaces of $V$ with respect to a given nonsingular quadratic form. Equipped with the inclusion relation of subspaces, $\mathcal Q$ is called a \emph{finite classical polar space}. The maximal totally isotropic or maximal totally singular subspaces of $V$ are called \emph{generators} and their dimension is called the \emph{rank} of $\mathcal Q$. $V$ is called the \emph{ambient vector space} of $\mathcal Q$. Table \ref{tab:1} lists all types of finite classical polar spaces of rank $r$ over $\mathbb F_q$ up to isomorphism, where $\delta$ allows a uniform treatment for all types of polar spaces in counting formulas later. Note that, for Hermitian polar spaces, the order $q$ of the underlying field must be a square. Moreover, for even $q$, the symplectic polar space $\mathrm{Sp}(2r,q)$ is isomorphic to the parabolic polar space $\Omega(2r+1,q)$. For further background on finite classical polar spaces, see \cite{HT}.

\begin{table}[htbp]
\centering
\begin{tabular}{cccccc}
\hline\noalign{\smallskip}
Form & $\dim(V)$ & Name & Type & $\delta$ \\
\noalign{\smallskip}\hline\noalign{\smallskip}
Alternating & $2r$ & Symplectic & $\mathrm{Sp}(2r,q)$ or $W(2r-1,q)$  & $0$ \\
Hermitian & $2r$ & Hermitian & $\mathrm{U}(2r,q)$ or $H(2r-1,q)$ & $-1/2$ \\
Hermitian & $2r+1$ & Hermitian & $\mathrm{U}(2r+1,q)$ or $H(2r,q)$ & $1/2$ \\
Quadratic & $2r$ & Hyperbolic & $\Omega^+(2r,q)$ or $Q^+(2r-1,q)$ & $-1$ \\
Quadratic & $2r+1$ & Parabolic & $\Omega(2r+1,q)$ or $Q(2r,q)$ & $0$ \\
Quadratic & $2r+2$ & Elliptic & $\Omega^-(2r+2,q)$ or $Q^-(2r+1,q)$ & $1$ \\
\noalign{\smallskip}\hline
\end{tabular}
\caption{Finite classical polar spaces of rank $r$}
\label{tab:1}
\end{table}

\begin{Proposition}\label{lem:basic counting}\emph{\cite[Lemma~1]{KSW}}
Let $\mathcal Q$ be a finite classical polar space of rank $r$ over $\mathbb F_q$ with the parameter $\delta$ as in Table $\ref{tab:1}$.
\begin{itemize}
   \item[$(1)$] For every $0\le k\le r$, the number of $k$-subspaces in $\mathcal Q$ is
    $$ \gaussm{r}{k}{Q}:=\gaussm{r}{k}{q}\prod_{i=0}^{k-1}(q^{r-i+\delta}+1). $$

   \item[$(2)$] For every $0\le t\le k\le r$, the number of $k$-subspaces in $\mathcal Q$ containing a fixed $t$-subspace of $\mathcal Q$ is
    $$ \gaussm{r-t}{k-t}{Q}=\gaussm{r-t}{k-t}{q}\prod_{i=0}^{k-t-1}(q^{r-t-i+\delta}+1). $$
\end{itemize}
\end{Proposition}

Let $1\le t\le k\le r$ and $\lambda$ be a positive integer. Let $\mathcal Q$ be a finite classical polar space of rank $r$ over $\mathbb F_q$. A collection $\mathcal P$ of $k$-subspaces in $\mathcal Q$, called \emph{blocks}, is called a \emph{$t$-$(r,k,\lambda)_Q$ design} if every $t$-subspace of $\mathcal Q$ is contained in exactly $\lambda$ blocks of $\mathcal P$. 
Here, the subscript $Q$ in $t$-$(r,k,\lambda)_Q$ denotes the type of $\mathcal Q$, which is determined by the type of the defining form of $\mathcal Q$ and the order $q$ of the underlying field. By \cite[Lemma~5]{KSW}, for every $0\leq i\leq t-1$, the number of blocks in $\mathcal P$ containing any given $i$-subspace of $\mathcal Q$ is $\lambda\gaussm{r-i}{t-i}{Q}/\gaussm{k-i}{t-i}{q}$. Consequently, a $t$-$(r,k,\lambda)_Q$ design can exist only if
\begin{align}\label{eq:nec}
\lambda\gaussm{r-i}{t-i}{Q}
\equiv 0\pmod{\gaussm{k-i}{t-i}{q}}
\quad\text{for every }0\leq i\leq t-1.
\end{align}

Wei{\ss} \cite{Wei} showed that, for any positive integers $t$ and $k$ satisfying $k>10.5t$, there exists an absolute constant $c>0$ such that, whenever $r\ge ck^2$, there exists a $t$-$(r,k,\lambda)_Q$ design for some positive integer $\lambda$, with at most $q^{21rt}$ blocks and no repeated blocks.

A $t$-$(r,k,1)_Q$ design is called a \emph{$Q$-Steiner system} and is denoted by $\mathcal{S}(t,k,r)_Q$. In particular, an $\mathcal S(1,r,r)_Q$ is called a \emph{spread}. The existence problem for spreads in finite classical polar spaces has been studied for decades, but is still not fully resolved (see \cite[Section~7.4]{HT}).  For $2\leq t<r$ and $k=r$, Schmidt and Wei{\ss}~\cite{SW} proposed the following conjecture.

\begin{Conjecture}\label{conj:sw}\emph{\cite{SW}}
Let $\mathcal Q$ be a finite classical polar space of rank $r\geq 3$ and type $Q$ over $\mathbb F_q$. An $\mathcal{S}(t,r,r)_Q$ with $2\leq t<r$ exists if and only if $t=r-1$ and $Q=\Omega^+(2r,q)$.
\end{Conjecture}

For $Q=\Omega^+(2r,q)$, Taylor~\cite[Theorem~11.61]{Tay92} showed that the special orthogonal group has two orbits on the generators of $Q$. Moreover, any $(r-1)$-subspace of $Q$ is contained in exactly two generators, one from each orbit. Hence, each orbit forms an $\mathcal S(r-1,r,r)_Q$.

For general finite classical polar spaces, Schmidt and Wei{\ss}~\cite{SW} obtained the following necessary condition for the existence of an $\mathcal S(t,r,r)_Q$.

\begin{Theorem}\label{thm:sw}\emph{\cite[Theorem~1.1]{SW}}
Let $\mathcal Q$ be a finite classical polar space of rank $r\geq 3$ and type $Q$. Let $q$ be a prime power. If an $\mathcal{S}(t,r,r)_Q$ with $1<t<r$ exists, then one of the following holds:
\begin{enumerate}
   \item[\textup{(i)}] $t=r-1$ and $Q=\mathrm{U}(2r+1,q^2)$ with $q\geq 3$;

   \item[\textup{(ii)}] $t=r-1$ and $Q=\Omega^-(2r+2,q)$ with $q\geq 3$;

   \item[\textup{(iii)}] $t=2$, $r$ is odd, and $Q=\mathrm{U}(2r+1,q^2)$;

   \item[\textup{(iv)}] $t=2$, $r$ is odd, and $Q=\Omega^-(2r+2,q)$;

   \item[\textup{(v)}] $t=r-1$ and $Q=\Omega^+(2r,q)$.
\end{enumerate}
\end{Theorem}

Theorem \ref{thm:sw} leaves several possible cases for the existence of $\mathcal{S}(t,r,r)_Q$. In Section~\ref{sec:r=k},
we establish two nonexistence results. First, Proposition \ref{lem:t=r-1} shows that there is no $\mathcal{S}(r-1,r,r)_Q$ if
$Q=\mathrm{U}(2r+1,q^2)$ with $r\geq 4$, or $Q=\Omega^-(2r+2,q)$ with $r\geq 5$. Second, Proposition~\ref{lem:t=2} shows that there is no $\mathcal{S}(2,r,r)_Q$ if $Q=\mathrm{U}(2r+1,q^2)$ with $r\geq 4$. Combining these results with previously known nonexistence results, we obtain the following sharper necessary condition.

\begin{Theorem}\label{thm:main1}
Let $\mathcal Q$ be a finite classical polar space of rank $r\geq 3$ and type $Q$. Let $q$ be a prime power. 
If an $\mathcal{S}(t,r,r)_Q$ exists with $1<t<r$, then one of the following holds:
\begin{enumerate}
    \item[\textup{(i)}] $t=3$, $r=4$ and $Q=\Omega^-(10,q)$ with $q\geq 4$;

    \item[\textup{(ii)}] $t=2$, $r=3$ and $Q=\mathrm{U}(7,q^2)$ with $q\geq 3$;

    \item[\textup{(iii)}] $t=2$, $r$ is odd and $Q=\Omega^-(2r+2,q)$ with $(r,q)\notin\{(3,2),(3,3),(5,2)\}$;

    \item[\textup{(iv)}] $t=r-1$ and $Q=\Omega^+(2r,q)$.
\end{enumerate}
\end{Theorem}

Previous work on nontrivial $Q$-Steiner systems has focused mainly on the case $k=r$, in which the blocks are generators of the polar space. However, much less is known about the existence of $Q$-Steiner systems with $1<t<k<r$. We consider the case $k=r-1$. When $t=r-1$, the collection of all $(r-1)$-subspaces of $\mathcal Q$ clearly forms an $\mathcal S(r-1,r-1,r)_Q$. In Section \ref{sec:k=r-1}, we prove that, for $r\geq 5$, no $\mathcal S(t,r-1,r)_Q$ exists for $1\leq t<r-1$. 

\begin{Theorem}\label{thm:main2}
Let $\mathcal Q$ be a finite classical polar space of rank $r\geq 5$ and type $Q$. For $1\leq t\leq r-1$, an $\mathcal{S}(t,r-1,r)_Q$ exists if and only if $t=r-1$.
\end{Theorem}

\section{Preliminaries}\label{sec:pre}

Association schemes play a central role in algebraic combinatorics and have applications in coding theory, graph theory, and experimental designs (cf. \cite{Bailey, BBIT21, BI84, BCN89}). In this section, we recall the basic definitions and properties of symmetric association schemes, and then consider those arising from finite classical polar spaces.

\subsection{Association schemes}\label{sec:AS}

Let $d$ be a nonnegative integer. A symmetric $d$-class \emph{association scheme} $(X,\{R_i\}_{i=0}^d)$ consists of a nonempty finite set $X$ together with $d+1$ nonempty binary relations $R_0,R_1,\ldots,R_d$ satisfying the following conditions:
\begin{itemize}
   \item[$(1)$] $R_0=\{(x,x):x\in X\}$ is the identity relation, and the relations $R_0,\ldots,R_d$ form a partition of $X\times X$;

   \item[$(2)$] each relation is symmetric, that is, $(x,y)\in R_i$ implies $(y,x)\in R_i$;

   \item[$(3)$] for any $i,j,k\in\{0,1,\ldots,d\}$ and any $(x,y)\in R_k$, the number of elements $z\in X$ such that $(x,z)\in R_i$ and $(z,y)\in R_j$ is a constant $p_{ij}^k$ depending only on $i,j,k$, and not on the choice of $(x,y)\in R_k$.
\end{itemize}
The numbers $p_{ij}^k$ are called the \emph{intersection numbers} of the scheme. 

For $i\in\{0,1,\ldots,d\}$, let $A_i$ denote the adjacency matrix of $R_i$, whose $(x,y)$-entry is $1$ if $(x,y)\in R_i$ and $0$ otherwise. Then $A_0=I$ and $\sum_{i=0}^{d} A_i=J$, where $I$ and $J$ denote the identity matrix and the all-ones matrix, respectively. Let $\mathcal{A}=\{\sum_{i=0}^{d} a_i A_i : a_0, \dots, a_d \in \mathbb{R}\}.$
By the definition of the intersection numbers $p_{ij}^k$, $A_i A_j = \sum_{k=0}^{d} p_{ij}^k A_k$ for all $i,j\in\{0,1,\ldots,d\}$, and the symmetry of each matrix $A_i$ implies $p_{ij}^k=p_{ji}^k$ for all $i,j,k\in\{0,1,\ldots,d\}$. Thus $\mathcal{A}$ is a commutative algebra of dimension $d+1$ generated by $A_0,A_1,\ldots,A_d$, which is called the \emph{Bose--Mesner algebra} of the association scheme.

Since $A_0,A_1,\ldots,A_d$ are pairwise commuting symmetric matrices, they can be simultaneously diagonalized by an orthogonal matrix. Consequently, $\mathbb{R}^X$, the real vector
space whose coordinates are indexed by $X$, decomposes into the orthogonal direct sum of $d+1$ maximal common eigenspaces of $A_0,A_1,\ldots,A_d$ (cf. \cite[Section 2.3]{BI84}): $\mathbb{R}^X=V_0\perp V_1\perp\cdots\perp V_d$, where $V_0$ is the $1$-dimensional subspace spanned by the all-ones vector $\mathbf{1}=(1,1,\ldots,1)^\top$. 

For any subset $S\subseteq X$, let $\chi_S\in\mathbb R^X$ denote its \emph{characteristic vector}, where $\chi_S(x)=1$ if $x\in S$ and $0$ otherwise. For $1\leq h\leq d$, a subset $S$ is called an \emph{intriguing set of type $h$} if $\chi_S\in V_0\perp V_h$. An intriguing set is called \emph{trivial} if $S=\varnothing$ or $S=X$, and \emph{nontrivial} otherwise.

For $i\in \{0,1,\ldots,d\}$, let $E_i$ denote the orthogonal projector from $\mathbb{R}^X$ onto $V_i$, represented as a matrix with respect to the standard orthonormal basis of $\mathbb{R}^X$. Then $E_iE_j = \delta_{ij}E_i$ for all $i,j \in \{0,1,\ldots,d\}$, where $\delta_{ij}=1$ if $i=j$ and $0$ otherwise. Since $E_i$ is an orthogonal projector, $\dim V_i = \operatorname{rank}(E_i) = \operatorname{tr}(E_i)$ \text{(cf. \cite[Lemma 2.1]{Bailey})}.
In particular, $E_0=J/|X|$ (cf. \cite[Lemma 2.8]{Bailey}).
Furthermore, $E_0,E_1,\ldots,E_d$ are the primitive idempotents of the Bose--Mesner algebra $\mathcal{A}$ and form a basis for $\mathcal{A}$ (cf. \cite[Theorem 2.6]{Bailey} or \cite[Theorem 3.1]{BI84}).

Given that $\{A_0,A_1,\ldots,A_d\}$ and $\{E_0,E_1,\ldots,E_d\}$ are both bases of the Bose--Mesner algebra $\mathcal{A}$, there exist 
unique real numbers $P_i(j)$ and $Q_j(i)$ such that
$$ A_i=\sum_{j=0}^d P_i(j)E_j \qquad\text{and}\qquad E_j=\frac{1}{|X|}\sum_{i=0}^d Q_j(i)A_i. $$
Since $E_j$ is the orthogonal projector onto $V_j$, $P_i(j)$ is the eigenvalue of $A_i$ on $V_j$. Taking traces in the expression for $E_j$ and using $\operatorname{tr}(A_0)=|X|$ and $\operatorname{tr}(A_i)=0$ for every $i\neq 0$, we obtain $\dim V_j = \operatorname{tr}(E_j) = Q_j(0)$. The numbers $k_i:=P_i(0)$ and $m_j:=Q_j(0)$ are called the \emph{valencies} and \emph{multiplicities} of the scheme, respectively. They satisfy the following relation (cf. \cite[Theorem 3.5]{BI84}):
\begin{equation}\label{eq:PQ1}
m_jP_i(j)=k_iQ_j(i),\qquad 0\leq i,j\leq d.
\end{equation}

Furthermore, there exist unique nonnegative real numbers $q_{ij}^k$  (cf. \cite[Theorem 3.8]{BI84}) such that
\begin{equation}\label{eq:add}
E_i\circ E_j=\frac{1}{|X|}\sum_{k=0}^d q_{ij}^k E_k,\qquad 0\leq i,j\leq d,
\end{equation}
where $\circ$ denotes the Hadamard product of matrices. The numbers $q_{ij}^k$ are called the \emph{Krein parameters} of the scheme. Since $A_\ell\circ A_s=\delta_{\ell s}A_\ell$, we have
\[
\begin{aligned}
E_i\circ E_j
=\frac{1}{|X|^2}\sum_{\ell=0}^d
Q_i(\ell)Q_j(\ell)A_\ell
=\frac{1}{|X|^2}\sum_{k=0}^d
\left(\sum_{\ell=0}^d
Q_i(\ell)Q_j(\ell)P_\ell(k)\right)E_k.
\end{aligned}
\]
Comparing coefficients of $E_k$ in this expression and
\eqref{eq:add} gives
\begin{equation}\label{eq:Krein}
q_{ij}^k=\frac{1}{|X|}\sum_{\ell=0}^d Q_i(\ell)Q_j(\ell)P_\ell(k).
\end{equation}

The following result relates the vanishing of a Krein parameter to the size of an intriguing set.

\begin{Lemma}\label{lem:vanishing-Krein}\emph{\cite[Corollary~1.5]{BL}}
Let $(X,\{R_i\}_{i=0}^d)$ be a symmetric $d$-class association scheme. Suppose $q_{hh}^h=0$ for some $1\leq h\leq d$. Then every nontrivial intriguing set $S\subseteq X$ of type $h$ satisfies $|S|=|X|/2$.
\end{Lemma}

\subsection{Dual polar schemes}

We now specialize to the association schemes arising from finite classical polar spaces, called dual polar schemes. We collect the standard formulas for their valencies, multiplicities, and eigenvalues, and derive a formula for a Krein parameter needed in Section \ref{sec:r=k}.

Let $\mathcal Q$ be a finite classical polar space of rank $r$ over $\mathbb F_q$, with parameter $\delta$ as in Table \ref{tab:1}. Let $X$ be the set of all generators of $\mathcal Q$. For $0\leq i\leq r$, define
$$ R_i=\{(G,H)\in X\times X:\dim(G\cap H)=r-i\}. $$
Then $(X,\{R_i\}_{i=0}^r)$ is a symmetric $r$-class association scheme, called the \emph{dual polar scheme}. By Proposition \ref{lem:basic counting}, the number of generators of $\mathcal Q$ is
$$ |X|=\gaussm{r}{r}{Q}=\prod_{j=0}^{r-1}(1+q^{j+1+\delta}). $$
The valencies and multiplicities of the scheme are given
by (cf. \cite[Section~6.4.1]{BBIT21})
\begin{equation}\label{eq:valency}
k_i=q^{i(1+\delta)+\binom{i}{2}}
\gaussm{r}{i}{q},\qquad 0\leq i\leq r,
\end{equation}
and
\begin{equation}\label{eq:multiplicity}
m_i=q^i\gaussm{r}{i}{q}
\frac{1+q^{r+\delta+1-2i}}{1+q^{r+\delta+1-i}}
\prod_{j=0}^{i-1}
\frac{1+q^{r+\delta-j}}{1+q^{j-\delta}},
\qquad 0\leq i\leq r.
\end{equation}

With the standard ordering of the primitive idempotents, the eigenvalue $P_i(j)$ of $A_i$ on $V_j$ is given by
(cf. \cite[Equation~(2.5)]{SW})
\begin{equation}\label{eq:Pij}
P_i(j)=\frac{k_i}{\gaussm{r}{j}{q}}
\sum_{\ell=0}^{i}(-1)^\ell
\gaussm{r-i}{j-\ell}{q}
\gaussm{i}{\ell}{q}
q^{\ell(\ell-i-1-\delta)},
\qquad 0\leq i,j\leq r,
\end{equation}
where $\gaussm{a}{b}{q}=0$ whenever $b<0$ or $b>a$. Setting $j=r$ in \eqref{eq:Pij}, only the term $\ell=i$
is nonzero. Hence
\begin{equation}\label{eq:PQ3}
P_i(r)= (-1)^i k_iq^{-i(1+\delta)} =(-1)^i q^{\binom{i}{2}}\gaussm{r}{i}{q}.
\end{equation}
Moreover, setting $j=r$ in \eqref{eq:PQ1} gives
\begin{equation}\label{eq:Q_r(i)}
Q_r(i)=\frac{m_rP_i(r)}{k_i}=m_r(-q^{-1-\delta})^i,
\end{equation}
where the last equality follows from \eqref{eq:valency} and \eqref{eq:PQ3}.

Recall the following identity for Gaussian binomial coefficients, which holds for every $z\in\mathbb R$ (cf. \cite[Appendix]{SW}):
\begin{equation}\label{eq:gs}
\prod_{j=0}^{r-1}(1+zq^j)
=\sum_{\ell=0}^{r}q^{\binom{\ell}{2}}
\gaussm{r}{\ell}{q}z^\ell.
\end{equation}
By \eqref{eq:Krein}, \eqref{eq:PQ3} and \eqref{eq:Q_r(i)}, we have
$$ q_{rr}^r=\frac{1}{|X|}\sum_{\ell=0}^r Q_r(\ell)^2P_\ell(r) = \frac{m_r^2}{|X|}\sum_{\ell=0}^r(-1)^\ell q^{\binom{\ell}{2}-2\ell(1+\delta)}\gaussm{r}{\ell}{q}. $$
Applying \eqref{eq:gs} with $z=-q^{-2-2\delta}$ yields
\begin{equation}\label{eq:qrrr}
q_{rr}^r
=\frac{m_r^2}{|X|}
\prod_{j=0}^{r-1}(1-q^{j-2-2\delta}).
\end{equation}
Since $q>1$ and $\delta\in\{-1,-\frac12,0,\frac12,1\}$, the product in \eqref{eq:qrrr} vanishes if and only if $2+2\delta\in\{0,1,\ldots,r-1\}$. Consequently, 
\begin{equation}\label{eq:zero-krein}
q_{rr}^r=0 \quad\text{if and only if}\quad r\geq 3+2\delta.
\end{equation}

\section{Proof of Theorem \ref{thm:main1}}\label{sec:r=k}

Let $\mathcal Q$ be a finite classical polar space of rank $r$, and let $X$ and $\mathcal L$ denote the sets of all generators and all $(r-1)$-subspaces of $\mathcal Q$, respectively. Let $(X,\{R_i\}_{i=0}^r)$ be the dual polar scheme, with adjacency matrices $A_0,\ldots,A_r$ and common eigenspaces $V_0,\ldots,V_r$ as defined in Section \ref{sec:AS}. Define the incidence matrix
$W=(W_{L,G})_{L\in\mathcal L,\,G\in X}$ by setting $W_{L,G}=1$ if $L\subseteq G$, and $W_{L,G}=0$ otherwise.

\begin{Lemma}\label{lem:incidence-kernel}
With the notation above, $\ker W=V_r$.
\end{Lemma}

\begin{proof}
Since $\ker(W^{\mathsf T}W)=\ker W$, it suffices to determine the eigenspace of $W^{\mathsf T}W$
corresponding to the eigenvalue $0$. For $G,H\in X$, the entry $(W^{\mathsf T}W)_{G,H}$ counts the $(r-1)$-subspaces contained in $G\cap H$. It is equal to $\gaussm{r}{1}{q}$ if $G=H$, to $1$ if $\dim(G\cap H)=r-1$, and to $0$ otherwise. Hence
$$ W^{\mathsf T}W=\gaussm{r}{1}{q}I+A_1. $$
It follows from \eqref{eq:valency} that $k_1=q^{1+\delta}\gaussm{r}{1}{q}$. By \eqref{eq:Pij}, the eigenvalue of $A_1$ on $V_j$ is
$$
\begin{aligned}
P_1(j)
=\frac{k_1}{\gaussm{r}{j}{q}}
\left(
\gaussm{r-1}{j}{q}
-q^{-1-\delta}\gaussm{r-1}{j-1}{q}
\right)
=q^{1+\delta}\gaussm{r-j}{1}{q}
-\gaussm{j}{1}{q},
\qquad 0\leq j\leq r.
\end{aligned}
$$
Consequently, the eigenvalue of $W^{\mathsf T}W$ on $V_j$ is
$$
\begin{aligned}
\gaussm{r}{1}{q}+P_1(j)
=q^{1+\delta}\gaussm{r-j}{1}{q}
+\gaussm{r}{1}{q}-\gaussm{j}{1}{q}=(q^{1+\delta}+q^j)\gaussm{r-j}{1}{q}.
\end{aligned}
$$
Since $q>1$, this eigenvalue is positive for $0\leq j<r$ and zero for $j=r$. Thus the eigenspace of $W^{\mathsf T}W$ corresponding to the eigenvalue $0$ is precisely $V_r$. Consequently, $\ker W=V_r$.
\end{proof}

\begin{Proposition}\label{lem:t=r-1}
If $Q=\mathrm{U}(2r+1,q^2)$ with $r\geq 4$, or $Q=\Omega^-(2r+2,q)$ with $r\geq 5$, then there is no $\mathcal{S}(r-1,r,r)_Q$.
\end{Proposition}

\begin{proof}
Suppose, to the contrary, that $(\mathcal Q,\mathcal P)$ is an $\mathcal{S}(r-1,r,r)_Q$ for one of the two types in the statement. Let $s$ denote the order of the underlying finite field of $\mathcal Q$. Thus
$$
(s,\delta)=
\begin{cases}
(q^2,\frac12),&
Q=\mathrm{U}(2r+1,q^2),\\
(q,1),&
Q=\Omega^-(2r+2,q).
\end{cases}
$$
In particular, $s>1$ and $\delta>0$.

Since every $(r-1)$-subspace of $\mathcal Q$ is contained in exactly one block of $\mathcal P$, 
$$
W\chi_{\mathcal P}=\mathbf 1_{\mathcal L},
$$
where $\mathbf 1_{\mathcal L}$ denotes the all-ones vector indexed by $\mathcal L$. On the other hand, Proposition~\ref{lem:basic counting},
with $t=r-1$ and $k=r$, shows that every $(r-1)$-subspace of $\mathcal Q$ is contained in exactly $s^{1+\delta}+1$ generators. Therefore,
$$
W\mathbf 1_X=(s^{1+\delta}+1)\mathbf 1_{\mathcal L},
$$
where $\mathbf 1_X$ denotes the all-ones vector indexed by $X$. It follows that
\[
W\left(
\chi_{\mathcal P}
-\frac{1}{s^{1+\delta}+1}\mathbf 1_X
\right)=0.
\]
By Lemma~\ref{lem:incidence-kernel}, we have
\begin{align}\label{eq:chiP}
\chi_{\mathcal P}
-\frac{1}{s^{1+\delta}+1}\mathbf 1_X
\in\ker W=V_r.
\end{align}
Since $\mathbf 1_X\in V_0$ and $V_0\perp V_r$, taking
the inner product with $\mathbf 1_X$ gives
\[
|\mathcal P|=\frac{|X|}{s^{1+\delta}+1}.
\]
As $s>1$ and $\delta>0$, we have
\[
0<|\mathcal P|<\frac{|X|}{2}.
\]
By \eqref{eq:chiP}, $\chi_{\mathcal P}\in V_0\perp V_r$. Thus $\mathcal P$ is a nontrivial intriguing set of type $r$.

In both types of $Q$, the hypotheses on $r$ ensure that $r\geq 3+2\delta$. By \eqref{eq:zero-krein}, we have
$q_{rr}^r=0$. Lemma~\ref{lem:vanishing-Krein} then implies that $|\mathcal P|=|X|/2$, a contradiction.
\end{proof}

\begin{Proposition}\label{lem:t=2}
If $Q=\mathrm{U}(2r+1,q^2)$ with $r\geq 4$, then there is no $\mathcal{S}(2,r,r)_Q$.
\end{Proposition}

\begin{proof}
Suppose, to the contrary, that $(\mathcal Q,\mathcal P)$ is an $\mathcal{S}(2,r,r)_Q$ with $Q=\mathrm{U}(2r+1,q^2)$. Let $V$ be the ambient vector space of $\mathcal Q$. Choose a nonisotropic vector $v\in V$ with respect to the defining Hermitian form, and
let $H=v^\perp$. Then $H$ is a nondegenerate hyperplane of $V$ of dimension $2r$. The restriction of $\mathcal Q$ to $H$, namely
$$
\mathcal Q'=\{U\in\mathcal Q:U\subseteq H\},
$$
is a Hermitian polar space of rank $r$ and type $Q'=\mathrm{U}(2r,q^2)$ (cf. \cite[Table~2]{KSW}). 

Set
$$
\mathcal C=\{B\in\mathcal P:B\subseteq H\}.
$$
By \cite[Theorem~7]{KSW}, $(\mathcal Q',\mathcal C)$ is a $1$-$(r,r,q+1)_{Q'}$ design. Then 
\begin{align}\label{eq:numblocks}
|\mathcal C|=(q+1)\frac{\gaussm{r}{1}{Q'}}{\gaussm{r}{1}{q^2}}=(q+1)(q^{2r-1}+1).
\end{align}
Moreover, any two distinct blocks of $\mathcal C$ intersect in dimension at most $1$, since every $2$-subspace of $\mathcal Q$ is contained in exactly one block of $\mathcal P$.

Let $X'$ be the set of all generators of $\mathcal Q'$, and let $(X',\{R_i'\}_{i=0}^r)$ be its dual polar scheme. Denote its adjacency matrices and primitive idempotents by $A_0',\ldots,A_r'$ and $E_0',\ldots,E_r'$, respectively, and its multiplicities by $m_0',\ldots,m_r'$. Note that $\mathcal C\subseteq X'$. The underlying field of $\mathcal Q'$ has order $q^2$, and its parameter $\delta'=-1/2$. Applying \eqref{eq:Q_r(i)} with these parameters, we obtain
$$
Q_r'(i)
=m_r'\bigl(-(q^2)^{-1/2}\bigr)^i
=m_r'(-q^{-1})^i,
\qquad 0\leq i\leq r.
$$
Consequently, 
$$
E_r'=\frac{1}{|X'|}\sum_{i=0}^r Q_r'(i)A_i' =\frac{m_r'}{|X'|}
\sum_{i=0}^r(-q^{-1})^iA_i'.
$$
For $G,K\in X'$, the entry $(A_i')_{G,K}$ is $1$ precisely
when $i=r-\dim(G\cap K)$, and is $0$ otherwise. Hence
\begin{align}\label{eq:E'GK}
(E_r')_{G,K}
=\frac{m_r'}{|X'|}
(-q^{-1})^{r-\dim(G\cap K)}.
\end{align}

Let $T$ be the submatrix of $E_r'$ whose rows and columns are both indexed by $\mathcal C$. By \eqref{eq:E'GK}, every diagonal entry of $T$ equals $m_r'/|X'|$. Thus
\begin{align}\label{eq:trT}
\operatorname{tr}(T)=\frac{|\mathcal C|m_r'}{|X'|}.
\end{align}
Since $T$ is symmetric,
\begin{align}\label{eq:trT2}
\operatorname{tr}(T^2)=\sum_{G\in\mathcal C}\sum_{K\in\mathcal C}T_{G,K}T_{K,G}=\sum_{G\in\mathcal C}\sum_{K\in\mathcal C}(T_{G,K})^2.
\end{align}

To compute the sum in \eqref{eq:trT2}, we fix $G\in\mathcal C$ and determine the number of blocks $K\in\mathcal C$ for each possible value of $\dim(G\cap K)$. Since $(\mathcal Q',\mathcal C)$ is a $1$-$(r,r,q+1)_{Q'}$ design, each $1$-subspace of $G$ is contained in exactly $q$ other blocks of $\mathcal C$. Moreover, no block of $\mathcal C$ other than $G$ can contain two distinct $1$-subspaces of $G$, since any two distinct blocks of $\mathcal C$ intersect in dimension at most $1$. Thus exactly $q\gaussm{r}{1}{q^2}$ blocks of $\mathcal C$ intersect $G$ in dimension $1$. The remaining $|\mathcal C|-q\gaussm{r}{1}{q^2}-1$ blocks of $\mathcal C$ intersect $G$ trivially. Therefore, by \eqref{eq:E'GK}, for a fixed $G\in\mathcal C$, we have
$$
\begin{aligned}
\sum_{K\in\mathcal C}(T_{G,K})^2
=\frac{(m_r')^2}{|X'|^2}
\bigg(
1
+q\gaussm{r}{1}{q^2}q^{-2r+2}
+\bigl(|\mathcal C|-q\gaussm{r}{1}{q^2}-1\bigr)
q^{-2r}
\bigg).
\end{aligned}
$$
The expression on the right is independent of $G$.
Summing over all $G\in\mathcal C$ in \eqref{eq:trT2},
and using \eqref{eq:numblocks}, we obtain
$$
\begin{aligned}
\operatorname{tr}(T^2)
&=\frac{|\mathcal C|(m_r')^2}{|X'|^2}
\left(
1+q\gaussm{r}{1}{q^2}q^{-2r+2}
+\bigl(|\mathcal C|-q\gaussm{r}{1}{q^2}-1\bigr)
q^{-2r}
\right)=\frac{|\mathcal C|(m_r')^2}{|X'|^2}
\frac{(q+1)^2}{q}.
\end{aligned}
$$
Applying \eqref{eq:multiplicity} to $\mathcal Q'$, with field order $q^2$ and parameter $\delta'=-1/2$, gives
\begin{align}\label{eq:mreq}
m_r'
=q^{2r}\frac{1+q^{1-2r}}{1+q}
\prod_{j=0}^{r-1}
\frac{1+q^{2r-1-2j}}{1+q^{2j+1}}=q^{2r}\frac{1+q^{1-2r}}{1+q}=\frac{q(q^{2r-1}+1)}{q+1}
=\frac{q|\mathcal C|}{(q+1)^2}.
\end{align}
Consequently,
\begin{equation}\label{eq:trace-relation}
\operatorname{tr}(T^2)
=\frac{(\operatorname{tr}(T))^2}{m_r'}.
\end{equation}

Since $E_r'$ is an orthogonal projector, it is positive semidefinite. As $T$ is obtained by restricting both the rows and columns of $E_r'$ to $\mathcal C$, it is also positive semidefinite. Moreover, $\operatorname{rank}(T)\leq\operatorname{rank}(E_r')=m_r'$. Let $\lambda_1,\ldots,\lambda_w$ be the nonzero eigenvalues of $T$, where $w=\operatorname{rank}(T)\leq m_r'$. By the Cauchy--Schwarz inequality and \eqref{eq:trace-relation}, we have
\[
\begin{aligned}
(\operatorname{tr}(T))^2
&=\left(\sum_{i=1}^w\lambda_i\right)^2\leq w\sum_{i=1}^w\lambda_i^2=\operatorname{rank}(T)\operatorname{tr}(T^2)\leq m_r'\operatorname{tr}(T^2)
=(\operatorname{tr}(T))^2.
\end{aligned}
\]
Thus equality holds throughout. It follows that $w=m_r'$ and all nonzero eigenvalues of $T$ are equal.
Since the sum of eigenvalues of $T$ is $\operatorname{tr}(T)$, we obtain
\[
\lambda_1=\cdots=\lambda_{m_r'}
=\frac{\operatorname{tr}(T)}{m_r'}
=\frac{|\mathcal C|}{|X'|},
\]
where the last equality follows from \eqref{eq:trT}.

We now consider the row sums of $T$. For every
$G\in\mathcal C$, the preceding intersection counts and \eqref{eq:E'GK} give
\[
\begin{aligned}
\sum_{K\in\mathcal C}T_{G,K}
&=\frac{m_r'}{|X'|}
\left(
1+q\gaussm{r}{1}{q^2}(-q^{-1})^{r-1}
+\bigl(|\mathcal C|-q\gaussm{r}{1}{q^2}-1\bigr)
(-q^{-1})^r
\right)\\
&=\frac{m_r'}{|X'|}
\left(
1+(-1)^{r-1}
\frac{q^{r-1}-q^{2-r}}{q-1}
\right).
\end{aligned}
\]
Since this row sum is independent of $G$, the all-ones vector indexed by $\mathcal C$ is an eigenvector of $T$ with this row sum as its eigenvalue. If $r$ is even, then $r\geq 4$ and 
$
(q^{r-1}-q^{2-r})/(q-1)>1.
$
Thus this eigenvalue is negative, contradicting the positive semidefiniteness of $T$. If $r$ is odd, then $r\geq 5$. By \eqref{eq:mreq}, $|\mathcal C|=m_r'(q+1)^2/q$, and hence
$$
\begin{aligned}
&m_r'\left(
1+\frac{q^{r-1}-q^{2-r}}{q-1}
\right)-|\mathcal C|=
\frac{m_r'}{q-1}
(q^{r-3}-1)(q^2+q^{2-r})>0.
\end{aligned}
$$
Therefore, the row sum of $T$ is strictly greater than $|\mathcal C|/|X'|$. This contradicts the fact that every nonzero eigenvalue of $T$ equals $|\mathcal C|/|X'|$. This completes the proof.
\end{proof}

Let $(\mathcal Q,\mathcal P)$ be a $t$-$(r,k,\lambda)_Q$ design with $t\geq 2$, and let $L\in\mathcal Q$ be a $1$-dimensional subspace. Let $L^\perp$ denote the orthogonal complement of $L$ with respect to the underlying form of $\mathcal Q$. The quotient space $L^\perp/L$, equipped with the induced form, defines a finite classical polar space $\mathcal Q_L$ of rank $r-1$.
Set
$$
\mathcal P_L=\{B/L:B\in\mathcal P,\ L\subseteq B\}.
$$
By \cite[Theorem~6]{KSW},
$(\mathcal Q_L,\mathcal P_L)$ is a $(t-1)$-$(r-1,k-1,\lambda)_Q$ design, called the \emph{derived design} of $(\mathcal Q,\mathcal P)$ at $L$. 

We now prove Theorem~\ref{thm:main1}.

\begin{proof}[\bf Proof of Theorem \ref{thm:main1}]
Suppose that $(\mathcal Q,\mathcal P)$ is an $\mathcal{S}(t,r,r)_Q$ with $1<t<r$. By Theorem~\ref{thm:sw}, the parameters must satisfy at least one of the five cases listed there. We consider these cases in turn.

First, consider case \textup{(ii)} of Theorem \ref{thm:sw}. Thus $t=r-1$ and $Q=\Omega^-(2r+2,q)$ with $q\geq 3$. By Proposition \ref{lem:t=r-1}, we must have $r\leq 4$. Since $1<t<r$, it follows that $r\in\{3,4\}$. If $r=3$, then $t=2$, so this case is also covered by case \textup{(iv)} of Theorem \ref{thm:sw}, which will be considered later. It remains to consider $r=4$. In this case, $t=3$ and $Q=\Omega^-(10,q)$ with $q\geq 3$. If $q=3$, taking the derived design at any $1$-dimensional subspace $L\in\mathcal Q$ yields an $\mathcal{S}(2,3,3)_{\Omega^-(8,3)}$. However, the nonexistence column in Table 3 of \cite{KSW} rules out such a system. Thus $q\geq 4$, giving case~\textup{(i)} of the conclusion.

Next, consider cases \textup{(i)} and \textup{(iii)} of Theorem \ref{thm:sw}. In the former case, $t=r-1$ and $Q=\mathrm{U}(2r+1,q^2)$ with $q\geq 3$. By Proposition \ref{lem:t=r-1}, we must have $r\leq 3$. Since $1<t<r$, we have $r=3$ and $t=2$. In the latter case, $t=2$, $r$ is odd, and $Q=\mathrm{U}(2r+1,q^2)$. By Proposition \ref{lem:t=2}, we must have $r\leq 3$.
Since $1<t<r$, we again obtain $r=3$ and $t=2$. Thus, in either case, we have $t=2$, $r=3$, and $Q=\mathrm{U}(7,q^2)$. If $q=2$, taking the derived design at any $1$-dimensional subspace $L\in\mathcal Q$ yields an $\mathcal{S}(1,2,2)_{\mathrm U(5,4)}$, which is a spread
of the rank-two Hermitian polar space $\mathrm U(5,4)$. However, no such spread exists by \cite[Section~4, case~(C1)]{SW}. Consequently, $q\geq 3$, giving case \textup{(ii)} of the conclusion.

Now consider case \textup{(iv)} of Theorem~\ref{thm:sw}. Thus $t=2$, $r$ is odd, and $Q=\Omega^-(2r+2,q)$. The nonexistence column in Table 3 of \cite{KSW} rules out the parameter pairs $(r,q)\in\{(3,2),(3,3),(5,2)\}$. Hence $(r,q)\notin\{(3,2),(3,3),(5,2)\}$, giving
case \textup{(iii)} of the conclusion.

Finally, case \textup{(v)} of Theorem \ref{thm:sw} is precisely case \textup{(iv)} of the conclusion.
\end{proof}

\section{Proof of Theorem~\ref{thm:main2}}\label{sec:k=r-1}

We first apply the necessary divisibility condition \eqref{eq:nec} to obtain a restriction on the parameters for the existence of
$\mathcal{S}(t,r-1,r)_Q$. We then rule out the remaining case by a counting argument.

\begin{Lemma}\label{lem:k=t-1admissibility}
Let $\mathcal Q$ be a finite classical polar space of rank $r\geq 2$ and type $Q$. Let $1\leq t\leq r-1$ and $q$ be a prime power. If an $\mathcal{S}(t,r-1,r)_Q$ exists, then one of the following holds:
\begin{enumerate}
  \item[\textup{(i)}] $t=r-1$;
  \item[\textup{(ii)}] $t=r-2$ and
  $Q\in\{\mathrm{Sp}(2r,q),\Omega(2r+1,q)\}$.
\end{enumerate}
\end{Lemma}

\begin{proof}
The case $t=r-1$ gives \textup{(i)}, so assume that $1\leq t\leq r-2$, and put $h=r-t\geq 2$. Applying~\eqref{eq:nec} with $i=t-1$ and using Proposition \ref{lem:basic counting}, we obtain
$$
\gaussm{h+1}{1}{q}
\bigl(q^{h+1+\delta}+1\bigr)
\equiv 0 \pmod{\gaussm{h}{1}{q}}.
$$
Since $\gaussm{h+1}{1}{q}=q\gaussm{h}{1}{q}+1$ and $q^h-1=(q-1)\gaussm{h}{1}{q}$, it follows that
\begin{equation}\label{eq:near-generator-divisor}
\gaussm{h}{1}{q}\mid q^{1+\delta}+1.
\end{equation}

If $\delta=-1$ or $-1/2$, then
$$
0<q^{1+\delta}+1<q+1=\gaussm{2}{1}{q}\leq \gaussm{h}{1}{q},
$$
contradicting \eqref{eq:near-generator-divisor}. 

If $\delta=1/2$ or $1$, then 
$$
0<q^{1+\delta}+1\leq q^2+1<q^2+q+1 = \gaussm{3}{1}{q}\leq\gaussm{h}{1}{q}
$$
for $h\geq 3$. Thus by \eqref{eq:near-generator-divisor}, we must have $h=2$. If $\delta=1/2$, since $q$ is a square in this case, write $q=s^2$. Then \eqref{eq:near-generator-divisor} gives $s^2+1\mid s^3+1$, and hence $s^2+1\mid s-1$, a contradiction. If $\delta=1$, it gives $q+1\mid q^2+1$, and hence $q+1\mid 2$, also a contradiction.

Therefore, $\delta=0$. In this case, \eqref{eq:near-generator-divisor} forces $h=2$, giving $t=r-2$ and $Q\in\{\mathrm{Sp}(2r,q),\Omega(2r+1,q)\}$.
\end{proof}

Now we are in a position to give the proof of Theorem \ref{thm:main2}.

\begin{proof}[\bf Proof of Theorem~\ref{thm:main2}]
Sufficiency is immediate, since the collection of all $(r-1)$-subspaces of $\mathcal Q$ forms an $\mathcal{S}(r-1,r-1,r)_Q$. For necessity, suppose that $(\mathcal Q,\mathcal P)$ is an $\mathcal{S}(t,r-1,r)_Q$ with $1\leq t\leq r-2$. By Lemma \ref{lem:k=t-1admissibility}, we have $t=r-2$ and $Q\in\{\mathrm{Sp}(2r,q),\Omega(2r+1,q)\}$. In particular, $\delta=0$. Hence 
\begin{align}\label{eq:2-k=r-1}
|\mathcal P|=\frac{\gaussm{r}{r-2}{Q}}{\gaussm{r-1}{r-2}{q}} =\frac{q^r-1}{q^2-1}\prod_{j=3}^{r}(q^j+1).
\end{align}
If two distinct blocks $A,B\in\mathcal P$ were contained in the same generator, then $\dim(A\cap B)=r-2$, contrary to the defining property of an $\mathcal{S}(r-2,r-1,r)_Q$. Thus each generator of $\mathcal Q$ contains at most one block of $\mathcal P$. By Proposition \ref{lem:basic counting}, each block of $\mathcal P$ is contained in exactly $q+1$ generators of $\mathcal Q$, while the total number of generators is $\gaussm{r}{r}{Q}=\prod_{j=1}^{r}(q^j+1)$. Since each generator contains at most one block, it follows that
\begin{equation}\label{eq:1-k=r-1}
|\mathcal P|
\leq \frac{1}{q+1}\prod_{j=1}^{r}(q^j+1)
=\prod_{j=2}^{r}(q^j+1).
\end{equation}
Combining \eqref{eq:2-k=r-1} and~\eqref{eq:1-k=r-1}, we obtain $q^r-1\leq q^4-1$, which is impossible since $r\geq 5$.
\end{proof}

\section{Concluding remarks}

By Theorem~\ref{thm:main1}, the only cases that remain to be ruled out in order to settle Conjecture \ref{conj:sw} are $\mathcal{S}(2,3,3)_Q$ with $Q=\mathrm{U}(7,q^2)$ and $q\geq 3$; $\mathcal{S}(3,4,4)_Q$ with $Q=\Omega^-(10,q)$ and $q\geq 4$; and $\mathcal{S}(2,r,r)_Q$ with $Q=\Omega^-(2r+2,q)$, odd $r\geq 3$, and $(r,q)\notin\{(3,2),(3,3),(5,2)\}$. Proving nonexistence in these cases would settle the conjecture.

For $k=r-1$ and $1\leq t<k$, Lemma~\ref{lem:k=t-1admissibility} shows that a necessary condition for the existence of an $\mathcal{S}(t,r-1,r)_Q$ is $t=r-2$ and $Q\in\{\mathrm{Sp}(2r,q),\Omega(2r+1,q)\}$. By Theorem \ref{thm:main2}, these cases do not occur when $r\geq 5$. Hence, the remaining cases to consider are $\mathcal{S}(2,3,4)_Q$ with $Q\in\{\mathrm{Sp}(8,q),\Omega(9,q)\}$, and $\mathcal{S}(1,2,3)_Q$ with
$Q\in\{\mathrm{Sp}(6,q),\Omega(7,q)\}$. For $r=3$, Hering~\cite{Hering} constructed two line spreads of $\mathrm{Sp}(6,3)$, and Bartoli et al. \cite[Corollary~3.6]{BCMP} constructed line spreads of $\mathrm{Sp}(6,q)$ for every even prime power $q$. Since $\mathrm{Sp}(6,q)$ is isomorphic to $\Omega(7,q)$ when $q$ is even, these constructions yield examples of $\mathcal{S}(1,2,3)_Q$ for
$Q=\mathrm{Sp}(6,3)$, and for $Q\in\{\mathrm{Sp}(6,q),\Omega(7,q)\}$ with $q$ an even prime power.

For $k<r-1$, it would be interesting to determine which parameters with $2\leq t<k<r-1$ admit an $\mathcal{S}(t,k,r)_Q$.

\section*{Declaration of competing interest}

The authors declare that they have no known competing financial interests or personal relationships that could have appeared to influence the work reported in this paper.

\section*{Data availability}

Data sharing is not applicable to this article as no datasets were generated or analyzed during the current study.


\begin{thebibliography}{99}

\bibitem{Bailey}
R.A.~Bailey, Association Schemes: Designed Experiments, Algebra and Combinatorics, Cambridge Univ. Press, Cambridge, 2004.

\bibitem{BL}
J.~Bamberg and J.~Lansdown, Implications of vanishing Krein parameters on Delsarte designs, with applications in finite geometry, Algebraic Comb., 6 (2023), 197--212.

\bibitem{BBIT21}
E.~Bannai, E.~Bannai, T.~Ito, and R.~Tanaka, Algebraic Combinatorics, De Gruyter, Berlin/Boston, 2021.

\bibitem{BI84}
E.~Bannai and T.~Ito, Algebraic Combinatorics I: Association Schemes, Benjamin/Cummings, Menlo Park, CA, 1984.

\bibitem{BCMP}
D.~Bartoli, A.~Cossidente, G.~Marino, and F.~Pavese, Line spreads of $W(2n-1,q)$, $q$ even, arXiv:2610.23664, 2026.

\bibitem{BEOVW}
M.~Braun, T.~Etzion, P.R.J.~\"Osterg{\aa}rd, A.~Vardy, and A.~Wassermann, Existence of $q$-analogs of Steiner systems, Forum Math. Pi, 4 (2016), e7.

\bibitem{BCN89}
A.E.~Brouwer, A.M.~Cohen, and A.~Neumaier, Distance-Regular Graphs, Ergeb. Math. Grenzgeb. (3), vol.~18, Springer-Verlag, Berlin, 1989.

\bibitem{Cameron74}
P.J.~Cameron, Generalisation of Fisher's inequality to fields with more than one element, in: Combinatorics (T.P.~McDonough and V.C.~Mavron, eds.), London Math. Soc. Lecture Note Ser., vol.~13, Cambridge Univ. Press, Cambridge, 1974, 9--13.

\bibitem{Cameron74-1}
P.J.~Cameron, Locally symmetric designs, Geom. Dedicata, 3 (1974), 65--76.

\bibitem{Delsarte76}
P.~Delsarte, Association schemes and $t$-designs in regular semilattices, J. Comb. Theory Ser. A, 20 (1976), 230--243.

\bibitem{FLV}
A.~Fazeli, S.~Lovett, and A.~Vardy, Nontrivial $t$-designs over finite fields exist for all $t$, J. Comb. Theory Ser. A, 127 (2014), 149--160.

\bibitem{Hering}
C.~Hering, Two new sporadic doubly transitive linear spaces, in: Finite Geometries (Winnipeg, Man., 1984), Lecture Notes in Pure and Appl. Math., vol.~103, Dekker, New York, 1985, 127--129.

\bibitem{HT}
J.W.P.~Hirschfeld and J.A.~Thas, General Galois Geometries, Springer, London, 2016.

\bibitem{KSS22}
P.~Keevash, A.~Sah, and M.~Sawhney, The existence of subspace designs, Proc. Lond. Math. Soc., (3) 131 (2025), e70071.

\bibitem{KSW}
M.~Kiermaier, K.U.~Schmidt, and A.~Wassermann, Designs in finite classical polar spaces, Des. Codes Cryptogr., 93 (2025), 1143--1162.

\bibitem{SW}
K.U.~Schmidt and C.~Wei{\ss}, Packings and Steiner systems in polar spaces, Comb. Theory, 3 (2023), no.~1, \#11.

\bibitem{Suzuki}
H.~Suzuki, On the inequalities of $t$-designs over a finite field, Eur. J. Comb., 11 (1990), 601--607.

\bibitem{Tay92}
D.E.~Taylor, The Geometry of the Classical Groups, vol. 9 of Sigma Series in Pure Mathematics, Heldermann Verlag, Berlin, 1992.

\bibitem{Wei}
C.~Wei{\ss}, Nontrivial $t$-designs in polar spaces exist for all $t$, Des. Codes Cryptogr., 93 (2025), 971--981.

\end{thebibliography}
\end{document}